\documentclass[preprint,11pt]{elsarticle}

\usepackage{lineno,hyperref}
\hypersetup{hidelinks}

\usepackage{amsmath,amsthm,amsfonts,amssymb,url}
\usepackage{booktabs}
\usepackage{float,enumerate,geometry}
\usepackage{algorithm}
\usepackage{algorithmicx}
\usepackage{algpseudocode,enumerate,enumitem}
\usepackage{xcolor}
\usepackage{graphicx,caption}
\setlist[itemize]{itemsep=-1pt} % itemize µÄÌõÄ¿¼ä¾àÎª 5pt
\setlist[enumerate]{itemsep=-1pt} % enumerate µÄÌõÄ¿¼ä¾àÎª 10pt

\usepackage{enumitem}
\setlist[itemize]{itemsep=-1pt} % itemize µÄÌõÄ¿¼ä¾àÎª 5pt
\setlist[enumerate]{itemsep=-1pt} % enumerate µÄÌõÄ¿¼ä¾àÎª 10pt

\journal{}
\newtheorem{theorem}{Theorem}[section]

\newtheorem{lemma}[theorem]{Lemma}
\newtheorem{corollary}[theorem]{Corollary}
\newtheorem{proposition}[theorem]{Proposition}

\newtheorem{remark}[theorem]{Remark}

\newcommand{\R}{\mathbb{R}}
\newcommand{\rev}[1]{\textcolor{blue}{#1}}
\begin{document}
%\linenumbers
\begin{frontmatter}

\title{Conditional Gradient Methods with Weighted Averaged Gradients for Multiobjective Optimization}

\author{Wang Chen\textsuperscript{a}, Yuelei Zhu\textsuperscript{b}, Yong Zhao\textsuperscript{b}, Weitian Wu\textsuperscript{c}}

\cortext[mycorrespondingauthor]{Email addresses: \href{mailto:chenwangff@163.com}{chenwangff@163.com} (Wang Chen),
\href{mailto:zyl1726477@163.com}{zyl1726477@163.com} (Yuelei Zhu),
\href{mailto:zhaoyongty@126.com}{zhaoyongty@126.com} (Yong Zhao),
\href{mailto:weitianwu@nbut.edu.cn }{weitianwu@nbut.edu.cn} (Weitian Wu)}

\address[mymainaddress]{School of Mathematical and Physical Sciences, Chongqing University of Science and Technology, Chongqing, 401331, China}
\address[mysecondaddress]{College of Mathematics and Statistics, Chongqing Jiaotong University, Chongqing 400074, China}
\address[mythirdaddress]{School of Statistics and Data Science, Ningbo University of Technology, Ningbo 315211, China}

\begin{abstract}
In this paper, we propose a multiobjective conditional gradient method with weighted averages of gradients (MCondG-WAG), which replaces the current gradients in the min-max linear subproblem by weighted averages of historical gradients. The method preserves the projection-free structure of the multiobjective conditional gradient method and uses three averaging schemes for the historical gradients: short-term averaging, exponential averaging, and long-term averaging. We establish an exact weighted-linearization representation of the averaged-gradient subproblem and clarify the role of objective-dependent additive constants, which distinguish the multiobjective setting from the single-objective one. Under Lipschitz continuity of the gradients, we derive an averaged-gradient error bound and prove, for the short-term scheme and for exponential averaging parameters, that the standard gap function and the averaged-gradient subproblem gap converge to zero. Under an additional convexity assumption, we establish one-sided bounds on the minimum componentwise objective difference relative to any feasible reference point for the short-term and exponential schemes. For the long-term scheme, we obtain a conditional rate result under the same convexity assumption and an additional averaged-gradient error assumption. Numerical experiments are conducted on a simple test problem and two machine learning applications, namely MultiMNIST and CelebA.
\end{abstract}


\end{frontmatter}

\section{Introduction}\label{sec1}

Multiobjective optimization concerns the simultaneous minimization of several, possibly conflicting, objective functions. In general, a single feasible point cannot minimize all objectives simultaneously, and hence
Pareto optimality provides the natural solution concept; see, e.g., \cite{miettinen1999nonlinear}. In this paper, we consider the following multiobjective optimization problem:
\begin{equation}\label{mop}
	\min_{x\in\Omega}\quad F(x)=(F_1(x),\ldots,F_m(x))^{\top},
\end{equation}
where $\Omega\subseteq\R^n$ is a nonempty compact convex set and each objective function $F_i:\R^n\to\R$ is continuously differentiable. Problems of this type arise in a wide range of applications, including machine learning, statistics, engineering design, and finance; see, e.g., \cite{oberdieck2016objective,jahangiri2024solving,gao2020multi}.

Conditional gradient methods, also known as Frank--Wolfe methods \cite{frank1956}, are attractive when a linear optimization oracle over $\Omega$ is inexpensive. They preserve feasibility by taking
convex combinations of feasible points and require only a linear optimization oracle. Assun\c{c}\~{a}o et al. \cite{assunccao2021conditional} extended this framework to multiobjective optimization and proposed the multiobjective conditional gradient (MCondG) method. At each iteration, MCondG solves a min-max linear subproblem based on the gradients of the objective functions at the current iterate. A solution of this subproblem determines a
common descent direction, while its optimal value defines a gap function that characterizes first-order Pareto
stationarity. The authors established convergence results for convex and nonconvex objectives and derived iteration-complexity bounds under several step-size strategies. Subsequent work has extended MCondG in several directions, including adaptive and nonmonotone step-size rules  \cite{gebrie2024adaptive,fan2025faster,upadhayay2024nonmonotone,mita2019nonmonotone}, away-step variants and improved rates \cite{gonccalves2024away,gonccalves2025improved}, composite objectives \cite{assunccao2024generalized}, vector optimization \cite{chen2023conditional}, unbounded feasible sets \cite{chen2024convergence}, Riemannian manifolds \cite{li2023generalized} and H\"{o}lder-continuous gradients \cite{chen2025conditionalb}. Despite these developments, the search direction in these methods is generally constructed using gradient information at the current iterate. An interesting and relatively unexplored question is whether
gradients computed at previous iterations can also be exploited to improve the search direction while retaining
the linear optimization structure of MCondG.

Historical information has been used to construct multiobjective descent directions. Chen et al. \cite{chen2023memory}
introduced a multiobjective memory gradient method in which the search direction combines the current
descent direction with information from previous iterations. They established convergence to Pareto critical
points under two step-size strategies.  Subsequent studies developed nonmonotone memory gradient methods \cite{bai2024nonmonotone,peng2025two}, Wolfe-type memory gradient methods \cite{peng2026memory} and robust memory gradient methods \cite{zhu2026memory}. These methods
incorporate historical information into the search direction in the decision space. In contrast, we incorporate historical gradients into the linearized min-max subproblem that determines the conditional gradient
direction. This distinction is important because the resulting method retains the projection-free nature of
MCondG and continues to rely on a linear optimization oracle over the feasible set.

A related idea has been studied in single-objective Frank--Wolfe optimization. Zhang et al. \cite{zhang2021accelerating} replaced the current
gradient in the Frank--Wolfe subproblem with a weighted average of gradients evaluated at previous iterates.
They considered short-term, exponential, and long-term averaging schemes and established convergence guarantees. Since the averaged gradient is updated recursively from previously computed gradients, this strategy does not require additional gradient evaluations. We therefore investigate whether weighted gradient averaging can also be incorporated into multiobjective conditional gradient methods.
	
However, extending this idea from scalar to multiobjective optimization is not straightforward. For a convex single objective, a weighted average of historical gradients admits an interpretation as a weighted combination of supporting hyperplanes. In the multiobjective case, each objective has its own sequence of gradients and function values. Consequently, the weighted
linearization representation involves objective-dependent additive constants. These constants cannot, in
general, be discarded or absorbed into a common normalization. Thus, the averaged-gradient subproblem
is not equivalent to minimizing the maximum of the corresponding global weighted linearizations, and the
single-objective surrogate-gap argument does not apply directly.
We propose a multiobjective conditional gradient method with weighted averages of gradients, referred to as MCondG-WAG. At each iteration, the current gradients in the MCondG subproblem are replaced by recursively updated weighted averages of historical gradients. We consider three averaging schemes: short-term, exponential and long-term averaging. The method preserves the projection-free structure of MCondG and reuses previously computed gradients. We also establish an exact weighted-linearization representation of the averaged-gradient subproblem and derive a normalized surrogate interpretation that explicitly accounts for the objective-dependent additive constants.

The main contributions of this paper are as follows.
\begin{itemize}
	\item We propose MCondG-WAG, a conditional gradient {method} that uses weighted averages of historical gradients in the multiobjective min-max linear subproblem. {The proposed method uses only a linear optimization oracle, preserves the projection-free structure of MCondG, and requires no additional gradient evaluations.}
	
	\item We establish an exact weighted-linearization representation of the averaged-gradient subproblem. We identify the objective-dependent additive constants and show that they prevent a direct reduction to the {single-objective} weighted-linearization and surrogate-gap analysis. This yields a normalized surrogate interpretation and an explicit averaged-gradient error estimate.
	
	\item For short-term averaging and {for admissible exponential averaging parameters}, we prove that the standard MCondG gap $\theta(x^k)$ and the averaged-gradient subproblem gap $\vartheta^{k+1}$ converge to zero, which implies that every accumulation point is Pareto critical. Under an additional convexity assumption, we obtain a one-sided bound on $\delta_k(x^*)$ relative to any feasible reference point and deduce that the accumulation points are weakly Pareto optimal. For long-term averaging, we give a conditional rate result under the same convexity assumption and identify the missing averaged-gradient error estimate.
\end{itemize}

The remainder of the paper is organized as follows. Section \ref{sec:2} introduces the notation and preliminaries. Section \ref{sec:3} presents the MCondG-WAG {method} and the three averaging {schemes}. Section \ref{sec:4} establishes the convergence results. Section \ref{num} reports numerical experiments on a simple test problem and two machine-learning applications. Finally, Section \ref{sec:conclusion} concludes the paper.

\section{Notation and Preliminaries}\label{sec:2}

Throughout this paper, $\langle\cdot,\cdot\rangle$ and $\|\cdot\|$ denote the standard inner product and the Euclidean norm in
$\R^n$,
respectively. 
Let $e=(1,1,\ldots,1)^{\top}\in\R^{m}$ and, for a positive integer $m$, let $\langle m\rangle:=\{1,\ldots,m\}$. For $u,v\in\R^{m}$, we use ``$\preceq$'' to denote the partial order induced by the nonnegative orthant, i.e.,
\begin{equation*}
	u\preceq v ~\Leftrightarrow ~v-u\in\R_{+}^{m}.
\end{equation*}

In multiobjective optimization, the concept of optimality is replaced by that of Pareto optimality; see, e.g., \cite{miettinen1999nonlinear}. A point $\bar{x}\in\Omega$ is said to be Pareto optimal if there is no $x\in\Omega$ such that $F(x)\preceq F(\bar{x})$ and $F(x)\neq F(\bar{x})$. A point $\bar{x}\in\Omega$ is said to be weakly Pareto optimal if there is no $x\in\Omega$ such that $F_{i}(x)< F_{i}(\bar{x})$ for all $i\in\langle m\rangle$. A point $\bar{x}\in\Omega$ is called Pareto critical for \eqref{mop} if
\begin{equation*}
	\max_{i\in\langle m\rangle}~\langle \nabla F_{i}(\bar{x}),p-\bar{x}\rangle\geq0,\quad\forall p\in\Omega.
\end{equation*}
{If the objective functions are convex, every Pareto critical point is weakly Pareto optimal}; see, e.g., \cite{miettinen1999nonlinear,assunccao2021conditional}. Since $\Omega$ is compact, its diameter $D=\max\{\|x-y\|:x,y\in\Omega\}$ is finite. Throughout the convergence analysis, we assume $D>0$.

For a given point $x\in\Omega$, the search direction of the MCondG method is
\begin{equation*}
	d(x)=p(x)-x,
\end{equation*}
where
\begin{equation}\label{opt_sol}
	p(x)\in\mathop{\arg\min}_{p\in\Omega}\max_{i\in\langle m\rangle}~\langle \nabla F_{i}(x),p-x \rangle.
\end{equation}
Since $\Omega$ is compact, it follows that \eqref{opt_sol} has a solution, and thus $p(x)$ is well defined. The optimal value of \eqref{opt_sol} is denoted by $\theta(x)$, i.e.,
\begin{equation*}
	\theta(x)
	=\min_{s\in\Omega}\max_{i\in\langle m\rangle}
	\langle \nabla F_{i}(x),s-x \rangle
	=\max_{i\in\langle m\rangle}
	\langle \nabla F_{i}(x),p(x)-x \rangle.
\end{equation*}

In the following, we state several properties of the function $\theta$; see \cite[Proposition 5]{assunccao2021conditional}.
\begin{lemma}\label{theta_property}
	The following statements hold:
	\begin{enumerate}
		\renewcommand{\theenumi}{\roman{enumi}}
\renewcommand{\labelenumi}{\rm(\theenumi)}
		\item $\theta(x)\leq0$ for all $x\in\Omega$\label{negative};
		\item $\theta(x)=0$ if and only if $x\in\Omega$ is a Pareto critical point of \eqref{mop};
		\item $\theta(x)$ is continuous.\label{theta_continuous}
	\end{enumerate}
\end{lemma}

In the following, we recall the MCondG method proposed in \cite{assunccao2021conditional}.

\begin{algorithm}[H]
	\caption{MCondG algorithm}\label{alg:MCondG}
	\begin{algorithmic}[1]
		\Require Initial point \(x^{0}\in\Omega\).
		\For{$k=0,1,\ldots$}
		\State Compute an optimal solution \(p(x^k)\) of
		\[
		p(x^k)\in\arg\min_{p\in\Omega}\max_{i\in\langle m\rangle}
		\langle\nabla F_i(x^k),p-x^k\rangle.
		\]
		\State Compute the search direction \(d^k\) as
		\[
		d^k=p(x^k)-x^k.
		\]
		\State Compute the step size \(t_k\in(0,1]\) using a prescribed strategy and iterate
		\[
		x^{k+1}=x^k+t_kd^k.
		\]
		\EndFor
	\end{algorithmic}
\end{algorithm}

\begin{remark}
	For the choice of the step size  $t_{k}$ in Step 4, Assun{\c{c}}{\~a}o et al. \cite{assunccao2021conditional} considered three strategies: Armijo, adaptive and diminishing step sizes. It is noteworthy that the sequence $\{x^{k}\}$ generated by MCondG remains in $\Omega$. Moreover, by Lemma \ref{theta_property}, MCondG can terminate only at a Pareto	critical point.
\end{remark}

We need to use Young's inequality \cite{young1912} in the following.

\begin{lemma} [Young's inequality]\label{young}
	For any $a,b\in\R^n$ and any $\delta>0$,
	\[
	\|a+b\|^2\le(1+\delta)\|a\|^2
	+\left(1+\frac{1}{\delta}\right)\|b\|^2.
	\]
\end{lemma}

\section{MCondG with weighted averages of gradients}\label{sec:3}

We describe the averaged-gradient construction and the MCondG-WAG method, and then specify the three averaging schemes considered in the convergence analysis.

\subsection{{The MCondG-WAG method}}

For each objective, we initialize the averaged gradient at the initial point and update it recursively. Specifically, setting \(G_i^0=\nabla F_i(x^0)\), we define
\begin{equation}\label{Gi_recursion}
	G_i^{k+1}=(1-\alpha_k)G_i^k+\alpha_k\nabla F_i(x^k),
	\qquad i\in\langle m\rangle,\ k\ge0.
\end{equation}
By induction on $k$, {the recursion \eqref{Gi_recursion} yields} the convex-combination representation
\begin{equation}\label{Gi}
	G_{i}^{k+1}=\sum_{j=0}^{k}\omega_{j}^{k}\nabla F_{i}(x^{j}),
\end{equation}
where
\begin{equation*}
	\omega_{j}^{k}=\alpha_{j}\prod_{l=j+1}^{k}(1-\alpha_{l}),\quad 1\le j\le k,
\end{equation*}
and
\begin{equation*}
	\omega_{0}^{k}=\prod_{l=1}^{k}(1-\alpha_{l}),
\end{equation*}
with the convention $\omega_0^0=1$. Clearly, $\omega_{j}^{k}\ge0$ and $\sum_{j=0}^{k}\omega_{j}^{k}=1$ for all $k\ge0$.

For each $i\in\langle m\rangle$ and $s\in\Omega$, define
\begin{equation}\label{Hx}
	H_{i}^{k+1}(s)=\sum_{j=0}^{k}\omega_{j}^{k}(F_{i}(x^{j})+\langle\nabla F_{i}(x^{j}),s-x^{j}\rangle).
\end{equation}

Using these averaged gradients, we obtain the following algorithm. At each iteration, MCondG-WAG updates
the gradient averages, solves a min-max linear optimization subproblem over $\Omega$, and moves from the current
iterate toward a solution of that subproblem.

\begin{algorithm}[htp]
	\caption{MCondG with weighted averages of gradients (MCondG-WAG)}\label{algo2}
	\begin{algorithmic}[1]
		\Require Initial point $x^{0}\in\Omega$ and $G_{i}^{0}=\nabla F_{i}(x^{0})$ for all $i\in\langle m\rangle$.
		\For{$k=0,1,\ldots$}
		\State Compute
		\begin{equation*}
			G_{i}^{k+1}=(1-\alpha_{k})G_{i}^{k}+\alpha_{k}\nabla F_{i}(x^{k}),\qquad i\in\langle m\rangle.
		\end{equation*}
		\State Compute an optimal solution $s^{k+1}$ of
		\begin{equation}\label{sub_opt_sol1}
			s^{k+1}\in\arg\min_{s\in\Omega}\max_{i\in\langle m\rangle} \langle G^{k+1}_{i} ,s-x^{k}\rangle.
		\end{equation}
		\State Compute the search direction $d^{k}$ as
		\begin{equation*}
			d^{k}=s^{k+1}-x^{k}.
		\end{equation*}
		\State Compute the step size $t_{k}\in(0,1]$ and iterate
		\begin{equation*}
			x^{k+1}=x^{k}+t_{k}d^{k}.
		\end{equation*}
		\EndFor
	\end{algorithmic}
\end{algorithm}

\begin{remark}
	Since $t_k\in[0,1]$ and $s^{k+1},x^k\in\Omega$, the update $x^{k+1}=x^k+t_k(s^{k+1}-x^k)$ is a convex combination. Therefore, $x^{k+1}\in\Omega$.
\end{remark}

The following lemma gives the exact relation between these weighted linearizations and the averaged-gradient subproblem.

\begin{lemma}\label{des_lema}
	Let $H_{i}^{k+1}(\cdot)$ be as in \eqref{Hx} and let
	\begin{equation*}
		c_{i}^{k}:=\sum_{j=0}^{k}\omega_{j}^{k}
		\left(F_{i}(x^{j})-\langle\nabla F_{i}(x^{j}),x^{j}\rangle\right).
	\end{equation*}
	Then, for all $k\ge0$, $i\in\langle m\rangle$ and $s\in\Omega$, the following statements hold:
	\begin{enumerate}
		\renewcommand{\theenumi}{\roman{enumi}}
		\renewcommand{\labelenumi}{\rm(\theenumi)}
		\item $H_{i}^{k+1}(s)=c_{i}^{k}+\langle G_{i}^{k+1},s\rangle$;
		\item if each $F_i$ is convex, then $H_{i}^{k+1}(s)\le F_{i}(s)$;
		\item $H_{i}^{k+1}(s)-H_{i}^{k+1}(x^{k})=\langle G_{i}^{k+1},s-x^{k}\rangle$, and consequently
		\begin{equation}\label{normalized_sub}
			s^{k+1}\in\arg\min_{s\in\Omega}\max_{i\in\langle m\rangle}
			\left\{H_{i}^{k+1}(s)-H_{i}^{k+1}(x^{k})\right\}.
		\end{equation}
	\end{enumerate}
\end{lemma}

\begin{proof}
	Item (i) follows from \eqref{Gi} and \eqref{Hx}, i.e.,
	\begin{equation*}
		\begin{aligned}
			H_{i}^{k+1}(s)
			&=\sum_{j=0}^{k}\omega_{j}^{k}F_{i}(x^{j})
	+\left\langle\sum_{j=0}^{k}\omega_{j}^{k}\nabla F_{i}(x^{j}),s\right\rangle
	-\sum_{j=0}^{k}\omega_{j}^{k}\langle\nabla F_{i}(x^{j}),x^{j}\rangle\\
	&=c_{i}^{k}+\langle G_{i}^{k+1},s\rangle.
		\end{aligned}
	\end{equation*}
	To show item (ii), we use the convexity of $F_i$, i.e.,
	$F_i(s)\ge F_i(x^j)+\langle\nabla F_i(x^j),s-x^j\rangle$ for all $j$, and the fact that $\sum_{j=0}^{k}\omega_j^k=1$. Hence, \eqref{Hx} implies that
	\[
	H_{i}^{k+1}(s)
	\le\sum_{j=0}^{k}\omega_{j}^{k}F_{i}(s)
	=F_{i}(s).
	\]
	From item (i),  we have
	\begin{equation*}
		\begin{aligned}
		H_{i}^{k+1}(s)-H_{i}^{k+1}(x^{k})
		&=\left(c_{i}^{k}+\langle G_{i}^{k+1},s\rangle\right)
		-\left(c_{i}^{k}+\langle G_{i}^{k+1},x^{k}\rangle\right)\\
		&=\langle G_{i}^{k+1},s-x^{k}\rangle.
		\end{aligned}
	\end{equation*}
	Combining this identity with \eqref{sub_opt_sol1} yields \eqref{normalized_sub}. Therefore, item (iii) holds.
\end{proof}

\begin{remark}\label{rem:constants}
	The constants $c_i^k$ and the values $H_i^{k+1}(x^k)$ in \eqref{normalized_sub} depend on the index $i$. Therefore, the two min-max problems
	\[
	\min_{s\in\Omega}\max_{i\in\langle m\rangle}H_{i}^{k+1}(s)
	\qquad\text{and}\qquad
	\min_{s\in\Omega}\max_{i\in\langle m\rangle}
	\left\{H_{i}^{k+1}(s)-H_{i}^{k+1}(x^{k})\right\}
	\]
	do not have the same solution set in general. In particular, one cannot replace \eqref{normalized_sub} by
	\[
	s^{k+1}\in\arg\min_{s\in\Omega}\max_{i\in\langle m\rangle} H_i^{k+1}(s).
	\]
	This observation highlights a structural difference from the single-objective analysis of averaged-gradient
	Frank--Wolfe methods; see, in particular, \cite[Lemma 1(i)]{zhang2021accelerating}. It also explains why the {single-objective} long-term
	argument based on a surrogate gap does not extend directly to the multiobjective min-max setting; see Remark \ref{rem:LA}.
\end{remark}

\subsection{Parameter choices}\label{sec:params}

We consider three choices of the averaging parameter $\alpha_{k}$ and the step size $t_{k}$ in Algorithm \ref{algo2}. Their
convergence properties are established separately in Sections \ref{sec:SA}, \ref{sec:EA} and \ref{sec:LA}.

\begin{enumerate}
	\item[(SA)] \textbf{Short-term averaging.} We set
	\begin{equation}\label{SA}
		\alpha_{k}=\frac{4k}{4k+1},\qquad t_{k}=\frac{2}{k+2},\qquad k\ge0.
	\end{equation}
	The previous averaged gradient receives weight $1/(4k+1)$, whereas the current gradient receives weight $4k/(4k+1)$. Thus, as $k$ increases, $G_i^{k+1}$ places increasing emphasis on $\nabla F_i(x^k)$ and approaches the current gradient. {Consequently, the averaged gradients converge to the current gradients, and the subproblem data tend asymptotically to those of MCondG.} The step size $t_k=2/(k+2)$ is the standard diminishing rule used in the MCondG analysis.

	\item[(EA)] \textbf{Exponential averaging.} Let $\delta\in(0,1)$, $k_0\ge1$ and $1<c_1\le k_0+1$. We set
	\begin{equation}\label{EA}
		\alpha_{k}=\delta,\qquad
		t_{k}=\frac{c_1}{k+k_0+1},\qquad k\ge0.
	\end{equation}
	The current gradient has constant weight $\delta$, while the weights of older gradients decay geometrically. Indeed, for $\alpha_k=\delta$, the convex combination weights in \eqref{Gi} satisfy
	\[
	\omega_j^k=\delta(1-\delta)^{k-j}\quad(1\le j\le k),
	\qquad
	\omega_0^k=(1-\delta)^k.
	\]
	Thus, for each fixed $j\ge1$, its weight is multiplied by $1-\delta$ at every subsequent iteration. For the convergence analysis we choose $c_0>0$ satisfying
	\begin{equation}\label{EAcond}
		c_1^2\le
		\left[1-(1-\delta)\frac{(k_0+1)^2}{k_0^2}\right]\delta c_0^2.
	\end{equation}
	The constant $c_0$ is introduced solely for the analysis. This condition is used in the averaged-gradient error estimate for the EA scheme. 

	\item[(LA)] \textbf{Long-term averaging.} We set
	\begin{equation}\label{LA}
		\alpha_{k}=t_{k}=\frac{2}{k+2},\qquad k\ge0.
	\end{equation}
	This choice retains a long-term memory of the gradients, with the step size equal to the averaging parameter. Since $1-\alpha_k=k/(k+2)\to1$, the previous average receives an increasingly large weight, while the weight assigned to the current gradient tends to zero. In this case, the weights in \eqref{Gi} have the explicit form
	\[
	\omega_{j}^{k}=\dfrac{2(j+1)}{(k+1)(k+2)},\qquad 0\leq j\leq k.
	\]
	Hence, the influence of each fixed historical gradient decays polynomially, in contrast to the geometric decay in the EA scheme.
\end{enumerate}

For all three schemes, the initialization gives  \(G_i^0=\nabla F_i(x^0)\) and \(G_i^1=\nabla F_i(x^0)\). Moreover, \(t_0=1\) for SA and LA, while \(t_0=c_1/(k_0+1)\) for EA.

\section{Convergence analysis}\label{sec:4}

We now analyze the convergence properties of MCondG-WAG under the three averaging schemes introduced in Section \ref{sec:params}. The analysis relies on controlling the discrepancy between the averaged gradients and the current gradients, and on relating this discrepancy to both the objective differences and the standard MCondG gap function. Throughout this section, we impose the following smoothness assumption.

\medskip
\noindent\textbf{(A1)} For each $i\in\langle m\rangle$, the function $F_i$ is $L_i$-smooth on $\Omega$, i.e., there exists $L_i>0$ such that
\[
\|\nabla F_i(x)-\nabla F_i(y)\|\le L_i\|x-y\|,\qquad \forall x,y\in\Omega.
\]

Some of the results below additionally require the following convexity assumption.

\medskip
\noindent\textbf{(A2)} For each $i\in\langle m\rangle$, the function \(F_i\) is convex on \(\Omega\).

\begin{lemma}\label{err_lemma}
	Assume that (A1) holds, and let $L:=\max_{i\in\langle m\rangle}L_i$. Then, for all $x\in\Omega$, $i\in\langle m\rangle$ and $k\ge1$,
	\begin{equation*}
		\|G_{i}^{k}-\nabla F_{i}(x)\|\le L_iD\le LD.
	\end{equation*}
\end{lemma}

\begin{proof}
	By \eqref{Gi}, for $k\ge1$,
	\[
	G_{i}^{k}=\sum_{j=0}^{k-1}\omega_{j}^{k-1}\nabla F_{i}(x^{j}),
	\qquad
	\omega_j^{k-1}\ge0,
	\qquad
	\sum_{j=0}^{k-1}\omega_j^{k-1}=1.
	\]
	Therefore,
	\[
	\begin{aligned}
		\|G_{i}^{k}-\nabla F_{i}(x)\|
		&=\left\|\sum_{j=0}^{k-1}\omega_{j}^{k-1}
		\left(\nabla F_{i}(x^{j})-\nabla F_{i}(x)\right)\right\|\\
		&\le\sum_{j=0}^{k-1}\omega_{j}^{k-1}
		\|\nabla F_{i}(x^{j})-\nabla F_{i}(x)\|\\
		&\le L_i\sum_{j=0}^{k-1}\omega_{j}^{k-1}\|x^{j}-x\|
		\le L_iD\le LD.
	\end{aligned}
	\]
	This completes the proof.
\end{proof}

To quantify the componentwise objective difference relative to an arbitrary feasible reference point, for $k\ge0$ and $x^*\in\Omega$, define
\begin{equation}\label{delta}
	\delta_k(x^*):=\min_{i\in\langle m\rangle}\{F_i(x^k)-F_i(x^*)\}.
\end{equation}
Thus, $\delta_k(x^*)$ {in \eqref{delta} is} the smallest componentwise objective difference between the current iterate and the reference point $x^*$. In the subsequent analysis, we establish several properties of \(\delta_k(x^*)\) and derive upper-bound estimates for \(\delta_k(x^*)\) under each of the three averaging schemes.

\begin{lemma}\label{key_ineq}
	Assume that (A1) and (A2) hold. Let $\{x^k\}$ be generated by Algorithm \ref{algo2} with arbitrary $\alpha_k\in[0,1]$ and $t_k\in(0,1]$, {and let $x^*\in\Omega$}. Define
	\begin{equation*}
		E_{k+1}:=\max_{i\in\langle m\rangle}
		\|G_i^{k+1}-\nabla F_i(x^k)\|.
	\end{equation*}
	Then, for all $k\ge0$,
	\begin{equation}\label{key_ineq_eq}
		\max_{i\in\langle m\rangle}
		\langle\nabla F_{i}(x^{k}),s^{k+1}-x^{k}\rangle
		\le-\delta_k(x^*)+2E_{k+1}D.
	\end{equation}
\end{lemma}

\begin{proof}
	By the definition of $E_{k+1}$ and the Cauchy--Schwarz inequality, for each $i\in\langle m\rangle$,
	\[
	\begin{aligned}
		\langle\nabla F_i(x^k),s^{k+1}-x^k\rangle
		&=\langle G_i^{k+1},s^{k+1}-x^k\rangle
		+\langle\nabla F_i(x^k)-G_i^{k+1},s^{k+1}-x^k\rangle\\
		&\le\max_{i\in\langle m\rangle}\langle G_i^{k+1},s^{k+1}-x^k\rangle
		+E_{k+1}D.
	\end{aligned}
	\]
	Since $s^{k+1}$ minimizes $\max_i\langle G_i^{k+1},s-x^k\rangle$ over $\Omega$ and $x^*\in\Omega$,
	\[
	\max_{i\in\langle m\rangle}
	\langle G_i^{k+1},s^{k+1}-x^k\rangle
	\le\max_{i\in\langle m\rangle}
	\langle G_i^{k+1},x^*-x^k\rangle.
	\]
	Using the definition of $E_{k+1}$ again, we have
	\[
	\max_{i\in\langle m\rangle}
	\langle G_i^{k+1},x^*-x^k\rangle
	\le\max_{i\in\langle m\rangle}
	\langle\nabla F_i(x^k),x^*-x^k\rangle+E_{k+1}D.
	\]
	By the convexity of the objective functions,
	\[
	\max_{i\in\langle m\rangle}
	\langle\nabla F_i(x^k),x^*-x^k\rangle
	\le\max_{i\in\langle m\rangle}\{F_i(x^*)-F_i(x^k)\}
	=-\delta_k(x^*).
	\]
	Combining these estimates and taking the maximum over $i\in\langle m\rangle$ yields \eqref{key_ineq_eq}.
\end{proof}

\begin{lemma}\label{general_recurrence}
	Assume that (A1) and (A2) hold. Let \(\{x^k\}\) be generated by Algorithm \ref{algo2} with arbitrary \(\alpha_k\in[0,1]\) and \(t_k\in(0,1]\). Then, for \(x^*\in\Omega\) and \(k\ge0\),
	\[
	\delta_{k+1}(x^*)
	\le(1-t_k)\delta_k(x^*)
	+2t_kE_{k+1}D+\frac{L}{2}t_k^2D^2.
	\]
\end{lemma}

\begin{proof}
		By the $L$-smoothness of the objective functions, for each $i\in\langle m\rangle$,
	\[
	\begin{aligned}
		F_i(x^{k+1})\le F_i(x^k)
		+t_k\langle\nabla F_i(x^k),s^{k+1}-x^k\rangle
		+\frac{L}{2}t_k^2\|s^{k+1}-x^k\|^2
	\end{aligned}
	\]
	Since $s^{k+1},x^k\in\Omega$ and $D$ is the diameter of $\Omega$, we have
	$\|s^{k+1}-x^k\|\le D$, and hence
	\begin{equation}\label{sa_rate1}
		F_i(x^{k+1})
		\le F_i(x^k)
		+t_k\max_{i\in\langle m\rangle}\langle\nabla F_i(x^k),s^{k+1}-x^k\rangle
		+\frac{L}{2}t_k^2D^2.
	\end{equation}
	Combining this estimate with \eqref{key_ineq_eq} gives
	\[
	F_i(x^{k+1})
	\le F_i(x^k)-t_k\delta_k(x^*)
	+2t_kE_{k+1}D+\frac{L}{2}t_k^2D^2.
	\]
	Subtracting \(F_i(x^*)\) from both sides of the above inequality and taking the minimum over \(i\) yields the result.
\end{proof}

For \(k\ge0\), define
\begin{equation}\label{avg_gap_def}
	\vartheta^{k+1}:=\min_{s\in\Omega}\max_{i\in\langle m\rangle}
	\langle G_i^{k+1},s-x^k\rangle.
\end{equation}
By construction, \(\vartheta^{k+1}\) is the optimal value of subproblem \eqref{sub_opt_sol1} in Algorithm \ref{algo2}, i.e., $$\vartheta^{k+1}=\max_{i\in\langle m\rangle}
\langle G_i^{k+1},s^{k+1}-x^k\rangle.$$ 

The next lemma quantifies the discrepancy between \(\vartheta^{k+1}\), {defined in \eqref{avg_gap_def},} and \(\theta(x^k)\) in terms of \(E_{k+1}\).

\begin{lemma}\label{gap_relation}
	For every \(k\ge0\),
	\[
	\left|\vartheta^{k+1}-\theta(x^k)\right|\le E_{k+1}D.
	\]
\end{lemma}

\begin{proof}
	For every \(s\in\Omega\) and \(i\in\langle m\rangle\), the definition of \(E_{k+1}\) gives
	\[
	\langle G_i^{k+1},s-x^k\rangle
	\le\langle\nabla F_i(x^k),s-x^k\rangle
	+E_{k+1}\|s-x^k\|.
	\]
	Taking the maximum over \(i\) yields
	\[
	\max_{i\in\langle m\rangle}\langle G_i^{k+1},s-x^k\rangle
	\le\max_{i\in\langle m\rangle}\langle\nabla F_i(x^k),s-x^k\rangle
	+E_{k+1}\|s-x^k\|.
	\]
	Interchanging \(G_i^{k+1}\) and \(\nabla F_i(x^k)\) gives the reverse inequality, and hence
	\[
	\left|
	\max_{i\in\langle m\rangle}\langle G_i^{k+1},s-x^k\rangle
	-\max_{i\in\langle m\rangle}\langle\nabla F_i(x^k),s-x^k\rangle
	\right|
	\le E_{k+1}\|s-x^k\|
	\le E_{k+1}D.
	\]
	Since the right-hand side in the above relation is independent of \(s\), taking the minimum over \(s\in\Omega\) and using the definitions of \(\vartheta^{k+1}\) and \(\theta(x^k)\) yields
	\[
		\left|
		\min_{s\in\Omega}\max_{i\in\langle m\rangle}\langle G_i^{k+1},s-x^k\rangle
		-\min_{s\in\Omega}\max_{i\in\langle m\rangle}\langle\nabla F_i(x^k),s-x^k\rangle
		\right|
		\le E_{k+1}D.
	\]
	This completes the proof.
\end{proof}

\begin{proposition}\label{gap_convergence}
	Assume that (A1) holds, and let \(\{x^k\}\) be generated by Algorithm \ref{algo2}. Suppose that the following statements hold:
	\begin{enumerate}
				\renewcommand{\theenumi}{\roman{enumi}}
		\renewcommand{\labelenumi}{\rm(\theenumi)}
		\item \(t_k\) is decreasing, \(t_k\to0\), and \(kt_k\to a\) for some \(a>0\);
		\item \(\sum_{k=0}^{\infty}t_kE_{k+1}<\infty\) and \(\sum_{k=0}^{\infty}t_k^2<\infty\);
		\item \(E_{k+1}\to0\).
	\end{enumerate}
	Then \(\theta(x^k)\to0\) and \(\vartheta^{k+1}\to0\).
\end{proposition}

\begin{proof}
	Let \(p^k=p(x^k)\). By the definitions of \(\theta(x^k)\) and \(E_{k+1}\) and the Cauchy--Schwarz inequality, for each \(i\in\langle m\rangle\),
	\[
		\begin{aligned}
			\langle G_i^{k+1},p^{k}-x^k\rangle
			&=\langle \nabla F_i(x^k),p^{k}-x^k\rangle+\langle G_i^{k+1}-\nabla F_i(x^k),p^{k}-x^k\rangle\\
			&\le\max_{j\in\langle m\rangle}\langle \nabla F_j(x^k),p^{k}-x^k\rangle
			+E_{k+1}D\\
			&=\theta(x^k)
			+E_{k+1}D.
		\end{aligned}
	\]
	Since \(s^{k+1}\) minimizes the subproblem \eqref{sub_opt_sol1} and \(p^k\in\Omega\),
	\begin{equation}\label{error_seq1}
	\max_{i\in\langle m\rangle}
	\langle G_i^{k+1},s^{k+1}-x^k\rangle
	\le\max_{i\in\langle m\rangle}
	\langle G_i^{k+1},p^k-x^k\rangle
	\le\theta(x^k)+E_{k+1}D.
	\end{equation}
	For each \(i\in\langle m\rangle\), applying the first inequality with \(s^{k+1}\) in place of \(p^k\) and using \eqref{error_seq1} gives
	\begin{equation}\label{error_seq1_0}
	\max_{i\in\langle m\rangle}
	\langle\nabla F_i(x^k),s^{k+1}-x^k\rangle
	\le\theta(x^k)+2E_{k+1}D.
	\end{equation}
	By the \(L\)-smoothness of the objectives, \eqref{sa_rate1} and \eqref{error_seq1_0}, for every \(i\in\langle m\rangle\), we obtain
	\begin{equation}\label{error_seq1_1}
	F_i(x^{k+1})
	\le F_i(x^k)+t_k\theta(x^k)+2t_kE_{k+1}D+\frac{L}{2}t_k^2D^2.
	\end{equation}
	Summing over \(k\), for every \(i\) and \(K\ge0\), one has
	\[
	\sum_{k=0}^{K}t_k(-\theta(x^k))
	\le F_i(x^0)-F_i(x^{K+1})
	+2D\sum_{k=0}^{K}t_kE_{k+1}
	+\frac{L}{2}D^2\sum_{k=0}^{K}t_k^2.
	\]
	By (ii), the two series on the right-hand side of the above inequality converge. Since \(F_i\) is continuous on the compact set \(\Omega\), it is bounded below. Moreover, each term \(t_k(-\theta(x^k))\) is nonnegative. Hence, the partial sums are bounded above and 
	\begin{equation}\label{sumtk}
	\sum_{k=0}^{\infty}t_k(-\theta(x^k))<\infty.
	\end{equation}

	It remains to show that this summability in \eqref{sumtk} implies \(\theta(x^k)\to0\). Let
	\[
	M:=\max_{i\in\langle m\rangle}\max_{x\in\Omega}\|\nabla F_i(x)\|,
	\qquad C_\theta:=M+LD.
	\]
	Since \(D>0\) and \(L>0\), we have \(C_\theta>0\). For any \(x,y\in\Omega\) and any \(p\in\Omega\),
	\begin{equation*}
		\begin{aligned}
			\langle\nabla F_i(x),p-x\rangle-\langle\nabla F_i(y),p-y\rangle&=\langle\nabla F_i(x)-\nabla F_i(y),p-x\rangle\\
			&\quad+\langle\nabla F_i(y),y-x\rangle\\
			&\leq L\|x-y\|\|p-x\|+M\|y-x\|\\
			&\leq(LD+M)\|x-y\|\\
			&=C_\theta\|x-y\|
		\end{aligned}
	\end{equation*}
	which implies that	
	\[
	\left|\max_{i\in\langle m\rangle}\langle\nabla F_i(x),p-x\rangle
	-\max_{i\in\langle m\rangle}\langle\nabla F_i(y),p-y\rangle\right|
	\le C_\theta\|x-y\|.
	\]
	Taking the minimum over \(p\in\Omega\) shows that
	\begin{equation}\label{thetaxy}
		|\theta(x)-\theta(y)|\le C_\theta\|x-y\|,\qquad \forall x,y\in\Omega.
	\end{equation}
	From \(\|x^{k+1}-x^k\|\le t_kD\) and \eqref{thetaxy}, we have
	\[
	|\theta(x^{k+1})-\theta(x^k)|\le C_\theta t_kD.
	\]
	
	Suppose for contradiction that \(\theta(x^k)\not\to0\). Since \(\theta(\cdot)\le0\) by Lemma \ref{theta_property}\eqref{negative}, there exist \(\varepsilon>0\) and infinitely many \(k\) such that \(\theta(x^k)\le-\varepsilon\). For such a \(k\), let
	\[
	N_k:=\left\lfloor\frac{\varepsilon}{4C_\theta t_kD}\right\rfloor.
	\]
	Since \(t_k\to0\) by item (i), we have \(N_k\to\infty\).
	For each \(j\in\{k,\ldots,k+N_k\}\), the monotonicity of $\{t_{j}\}$ gives \(t_j\le t_k\). Hence,
	$$\begin{aligned} \theta(x^j)-\theta(x^k) =\sum_{l=k}^{j-1}\bigl(\theta(x^{l+1})-\theta(x^l)\bigr) \le\sum_{l=k}^{j-1} \left|\theta(x^{l+1})-\theta(x^l)\right|\le C_\theta\sum_{l=k}^{j-1}t_lD. \end{aligned}$$
	That is,
	\begin{equation}\label{thetaxy1}
	\theta(x^j)
	\le\theta(x^k)+C_\theta\sum_{l=k}^{j-1}t_lD
	\le-\varepsilon+C_\theta N_kt_kD
	\le-\frac{3\varepsilon}{4}.
	\end{equation}
	For all sufficiently large \(k\), items (i) and (iii) imply, respectively, 
	\begin{equation}\label{thetaxy2}
		2E_{j+1}D\le\dfrac{\varepsilon}{8}\qquad{\rm and }\qquad\frac{L}{2}t_jD^2\le\dfrac{\varepsilon}{8}
	\end{equation}
	From \eqref{error_seq1_1}, \eqref{thetaxy1} and \eqref{thetaxy2}, we have
	\[
	F_i(x^{j+1})\le F_i(x^j)-\frac{\varepsilon}{2}t_j,
	\qquad j=k,\ldots,k+N_k.
	\]
	Consequently,
	\[
	F_i(x^{k+N_k+1})
	\le F_i(x^k)-\frac{\varepsilon}{2}\sum_{j=k}^{k+N_k}t_j.
	\]
	Since \(t_j\) is decreasing,
	\begin{equation}\label{tj}
		\sum_{j=k}^{k+N_k}t_j\ge(N_k+1)t_{k+N_k}.
	\end{equation}
	By (i), \(kt_k\to a>0\). Since \(N_k\to\infty\), we have \(k+N_k\to\infty\), and
	\[
	\frac{N_k}{k}
	=\frac{1}{k}\left\lfloor\frac{\varepsilon}{4C_\theta t_kD}\right\rfloor
	\to\frac{\varepsilon}{4C_\theta aD}=:a_0>0.
	\]
	Since \(n t_n\to a\) and \(k+N_k\to\infty\), we also have
	\[
	(k+N_k)t_{k+N_k}\to a.
	\]
	Consequently,
	\begin{equation}\label{tj1}
	(N_k+1)t_{k+N_k}
	=\frac{N_k+1}{k+N_k}(k+N_k)t_{k+N_k}
	\to\frac{a_0}{1+a_0}\cdot a
	=\frac{a_0a}{1+a_0}>0.
	\end{equation}
	Set \(\rho:=\frac{a_0a}{2(1+a_0)}>0\). It follows from \eqref{tj} that
	\[
	\sum_{j=k}^{k+N_k}t_j\ge(N_k+1)t_{k+N_k}\ge\rho
	\]
	for all sufficiently large \(k\).
	We can therefore choose a subsequence \(k_1<k_2<\cdots\) of these indices, with \(k_1\) sufficiently large and \(k_{q+1}>k_q+N_{k_q}\) for all \(q\). The corresponding blocks
	\[
	B_q:=\{k_q,\ldots,k_q+N_{k_q}\}
	\]
	are pairwise disjoint. On each block \(B_q\), \eqref{thetaxy1} gives \(\theta(x^j)\le-\frac{3\varepsilon}{4}\), and \eqref{tj1} gives \(\sum_{j\in B_q}t_j\ge\rho\). Therefore,
	\begin{align*}
	\sum_{k=0}^{\infty}t_k(-\theta(x^k))
	&\ge\sum_{j\in\bigcup_{q=1}^{\infty}B_q}t_j(-\theta(x^j))\\
	&=\sum_{q=1}^{\infty}\sum_{j\in B_q}t_j(-\theta(x^j))\\
	&\ge\sum_{q=1}^{\infty}\frac{3\varepsilon}{4}\sum_{j\in B_q}t_j
	\ge\sum_{q=1}^{\infty}\frac{3\varepsilon}{4}\rho
	=\infty,
	\end{align*}
	contradicting \eqref{sumtk}. Hence \(\theta(x^k)\to0\).
	
	Finally, since \(\theta(x^k)\to0\) and \(E_{k+1}\to0\) by item (iii), Lemma \ref{gap_relation} gives
	\[
	|\vartheta^{k+1}|
	\le|\theta(x^k)|+E_{k+1}D
	\to 0.
	\]
	Thus \(\vartheta^{k+1}\to0\).
\end{proof}

\begin{corollary}\label{cor:pareto}
{Suppose that the assumptions of Proposition \ref{gap_convergence} hold. Then every accumulation point of \(\{x^k\}\) is Pareto critical. If, in addition, (A2) holds, then every accumulation point of \(\{x^k\}\) is weakly Pareto optimal.}
\end{corollary}

\begin{proof}
{Let \(\bar x\) be an accumulation point and let a subsequence \(\{x^{k_j}\}\) converge to \(\bar x\). Proposition \ref{gap_convergence} gives \(\theta(x^{k_j})\to0\), and the continuity of \(\theta\) from Lemma \ref{theta_property} yields \(\theta(\bar x)=0\). Hence \(\bar x\) is Pareto critical. If (A2) holds, weak Pareto optimality follows from Pareto criticality under convexity.}
\end{proof}

\subsection{Short-term averaging}\label{sec:SA}

For the SA parameters \eqref{SA}, we have \(1-\alpha_k=1/(4k+1)\) and \(t_k=2/(k+2)\). From the update identity
\[
G_i^{k+1}-\nabla F_i(x^k)
=(1-\alpha_k)\bigl(G_i^k-\nabla F_i(x^k)\bigr)
\]
and Lemma \ref{err_lemma}, it follows that, for \(k\ge1\),
\[
E_{k+1}\le(1-\alpha_k)LD=\frac{LD}{4k+1}.
\]
For \(k=0\), \(E_1=0\).

\begin{theorem}\label{SA_gap_convergence}
	Assume that (A1) holds. Let \(\{x^k\}\) be generated by Algorithm \ref{algo2} with the SA parameters \eqref{SA}. Then \(\theta(x^k)\to0\) and \(\vartheta^{k+1}\to0\).
\end{theorem}
\begin{proof}
	The step sizes satisfy $t_k\to0$ and $kt_k\to2>0$. Moreover, the error estimate above implies
	\[
	E_{k+1}\le\frac{LD}{4k+1}\to 0,\qquad
	\sum_{k=0}^{\infty}t_kE_{k+1}<\infty ,\qquad \sum_{k=0}^{\infty}t_k^2<\infty.
	\]
	Thus, all three conditions of Proposition \ref{gap_convergence} are satisfied, and we conclude that $\theta(x^k)\to0$ and $\vartheta^{k+1}\to0$.
\end{proof}

\begin{theorem}\label{convergence_sa0}
	Assume that (A1) and (A2) hold. Let \(\{x^k\}\) be generated by Algorithm \ref{algo2} with the SA parameters \eqref{SA}. Then, {for  \(x^*\in\Omega\) and}  \(k\ge1\),
	\[
	\delta_k(x^*)\le\frac{3LD^2}{k+1}.
	\]
	In particular, \(\delta_k(x^*)=O(LD^2/k)\).
\end{theorem}

\begin{proof}
	By Lemma \ref{general_recurrence} and the relation $E_{k+1}\le(1-\alpha_k)LD$, we have
	\[
	\delta_{k+1}(x^*)
	\le(1-t_k)\delta_k(x^*)
	+\left(2(1-\alpha_k)t_k+\frac{t_k^2}{2}\right)LD^2.
	\]
	Substituting the SA parameters gives
	\begin{equation}\label{deltak1}
	\delta_{k+1}(x^*)
	\le\frac{k}{k+2}\delta_k(x^*)
	+\frac{12k+10}{(4k+1)(k+2)^2}LD^2.
	\end{equation}
	We prove the bound by induction. For \(k=0\), we have \(t_0=1\) and \(E_1=0\). \eqref{deltak1} and Lemma \ref{general_recurrence} therefore give
	\[
	\delta_1(x^*)\le(1-t_0)\delta_0(x^*)+\frac{L}{2}t_0^2D^2=\frac{LD^2}{2}\le\frac{3LD^2}{2}.
	\]

	Now assume that \(\delta_k(x^*)\le 3LD^2/(k+1)\) for some \(k\ge1\). Then
	\begin{equation*}
		\begin{aligned}
				\delta_{k+1}(x^*)
			&\le\left[\frac{3k}{(k+1)(k+2)}
			+\frac{12k+10}{(4k+1)(k+2)^2}\right]LD^2\\
			&\le\left[\frac{3k}{(k+1)(k+2)}
			+\frac{3}{(k+1)(k+2)}\right]LD^2\\
			&=\frac{3}{(k+2)}LD^2.
		\end{aligned}
	\end{equation*}
	This completes the induction and the proof.
\end{proof}

\subsection{Exponential averaging}\label{sec:EA}

We next analyze the exponential averaging (EA) scheme. Unlike the SA scheme, which increasingly
emphasizes the current gradient, EA assigns a fixed weight to the current gradient and lets the weights of
older gradients decay geometrically. The key to the convergence analysis is the following sharper estimate
for the averaged-gradient error.

\begin{lemma}\label{EA_err}
	Assume that (A1) holds and that the EA parameters \eqref{EA} satisfy \eqref{EAcond}. Then, for every \(i\in\langle m\rangle\) and every \(k\ge0\),
	\begin{equation}\label{EA_err_bound}
		\|G_i^{k+1}-\nabla F_i(x^k)\|^2
		\le\frac{c_0^2L_i^2D^2}{(k+k_0)^2}.
	\end{equation}
\end{lemma}

\begin{proof}
	The proof is by induction. For \(k=0\), the left-hand side of \eqref{EA_err_bound} is zero because \(G_i^1=\nabla F_i(x^0)\). For \(k\ge1\), assume that
	\begin{equation}\label{EA_err_bound1}
	\|G_i^k-\nabla F_i(x^{k-1})\|^2
	\le\frac{c_0^2L_i^2D^2}{(k+k_0-1)^2}.
	\end{equation}
	 Using \eqref{EA} and Young's inequality (Lemma \ref{young}) with the parameter \(\delta\in(0,1)\), we have
	\[
	\begin{aligned}
		\|G_i^{k+1}-\nabla F_i(x^k)\|^2&=\|(1-\delta)G_i^k+\delta\nabla F_i(x^k)-\nabla F_i(x^k)\|^2\\
		&=(1-\delta)^2\|G_i^k-\nabla F_i(x^k)\|^2\\
		&=(1-\delta)^2\big\|(G_i^k-\nabla F_i(x^{k-1}))
		+(\nabla F_i(x^{k-1})-\nabla F_i(x^k))\big\|^2\\
		&\le (1-\delta)^2(1+\delta)
		\cdot\|G_i^k-\nabla F_i(x^{k-1})\|^2\\
		&\quad+(1-\delta)^2\left(1+\frac{1}{\delta}\right)
		 L_i^2\|x^{k-1}-x^k\|^2.
	\end{aligned}
	\]
	Since \(\|x^k-x^{k-1}\|^2\le t_{k-1}^2D^2\), and
	\[
	(1-\delta)^2(1+\delta)\le(1-\delta),
	\qquad
	(1-\delta)^2\left(1+\frac{1}{\delta}\right)\le\frac{1}{\delta},
	\]
	we obtain
	\begin{equation}\label{EA_err_bound2}
	\begin{aligned}
	\|G_i^{k+1}-\nabla F_i(x^k)\|^2
	&\le(1-\delta)\|G_i^k-\nabla F_i(x^{k-1})\|^2
	+\frac{L_i^2D^2}{\delta}t_{k-1}^2\\
	&=(1-\delta)\|G_i^k-\nabla F_i(x^{k-1})\|^2
	+\frac{c_1^2L_i^2D^2}{\delta(k+k_0)^2}.
	\end{aligned}
	\end{equation}
	By \eqref{EA_err_bound1} and \eqref{EA_err_bound2}, we get
	\[
	\|G_i^{k+1}-\nabla F_i(x^k)\|^2
	\le (1-\delta)\frac{c_0^2L_i^2D^2}{(k+k_0-1)^2}
	+\frac{c_1^2L_i^2D^2}{\delta(k+k_0)^2}.
	\]
	Factoring out \(\frac{L_i^2D^2}{(k+k_0)^2}\), we obtain
	\begin{equation}\label{EA_err_bound3}
	\begin{aligned}
	\|G_i^{k+1}-\nabla F_i(x^k)\|^2
	&\le\frac{L_i^2D^2}{(k+k_0)^2}
	\left[(1-\delta)c_0^2\frac{(k+k_0)^2}{(k+k_0-1)^2}
	+\frac{c_1^2}{\delta}\right]\\
	&\le\frac{L_i^2D^2}{(k+k_0)^2}
	\left[(1-\delta)c_0^2\frac{(k_0+1)^2}{k_0^2}
	+\frac{c_1^2}{\delta}\right].
	\end{aligned}
	\end{equation}
	For the last inequality, we use the fact that \(k\ge1\) implies \(k+k_0-1\ge k_0\), and that the function \(n\mapsto (n+1)^2/n^2\) is decreasing for \(n>0\). Consequently,
	\[
	\frac{(k+k_0)^2}{(k+k_0-1)^2}
	\le\frac{(k_0+1)^2}{k_0^2}.
	\]
	From  \eqref{EAcond}, it follows that
	\[
	(1-\delta)c_0^2\frac{(k_0+1)^2}{k_0^2}
	+\frac{c_1^2}{\delta}\le c_0^2,
	\]
	which combined with \eqref{EA_err_bound3} gives
	\[
	\|G_i^{k+1}-\nabla F_i(x^k)\|^2
	\le\frac{c_0^2L_i^2D^2}{(k+k_0)^2}.
	\]
	This completes the induction and the proof.
\end{proof}

\begin{theorem}\label{EA_gap_convergence}
	Assume that (A1) holds and let the EA parameters \eqref{EA} satisfy \eqref{EAcond}. Let \(\{x^k\}\) be generated by Algorithm \ref{algo2}. Then \(\theta(x^k)\to0\) and \(\vartheta^{k+1}\to0\).
\end{theorem}
\begin{proof}
	Since $t_k=c_1/(k+k_0+1)$, we have $t_k\to0$ and $kt_k\to c_1>0$. Moreover, Lemma \ref{EA_err} gives $E_{k+1}=O(1/k)$, so that $\sum_{k=0}^{\infty}t_kE_{k+1}<\infty$ and $\sum_{k=0}^{\infty}t_k^2<\infty$. Thus, all three conditions of Proposition \ref{gap_convergence} hold, and we conclude that $\theta(x^k)\to0$ and $\vartheta^{k+1}\to0$.
\end{proof}

\begin{theorem}\label{EA_rate}
	Assume that (A1) and (A2) hold and let the EA parameters \eqref{EA} satisfy \eqref{EAcond}. Let \(\{x^k\}\) be generated by Algorithm \ref{algo2}. Then, {for  \(x^*\in\Omega\) and}  \(k\ge1\),
	\begin{equation}\label{EA_rate_bound}
		\delta_k(x^*)\le\frac{C LD^2}{k+k_0},
	\end{equation}
	where
	\[
	C:=\max\left\{
	\frac{2c_0c_1+c_1^2/2}{c_1-1},\
	\frac{(k_0+1)B_0}{LD^2}
	\right\},\qquad
	B_0:=(1-t_0)R+\frac{L}{2}t_0^2D^2,
	\]
	and
	\[
	R:=\max_{i\in\langle m\rangle}
	\left(F_i(x^0)-\min_{x\in\Omega}F_i(x)\right).
	\]
	Here $R$ is the largest difference between an initial objective value and the minimum of the corresponding objective over $\Omega$.
\end{theorem}

\begin{proof}
	 We proceed by induction.  At \(k=0\), \(t_0=c_1/(k_0+1)\) and \(E_1=0\). By Lemma \ref{general_recurrence}, we have
	\begin{equation*}
	\delta_1(x^*)
	\le(1-t_0)\delta_0(x^*)+\frac{L}{2}t_0^2D^2.
	\end{equation*}
	Since \(F_i(x^*)\ge\min_{x\in\Omega}F_i(x)\) for every \(i\), we have
	\[
	\delta_0(x^*)=\min_{i\in\langle m\rangle}\{F_i(x^0)-F_i(x^*)\}\le R.
	\]
	Therefore the last expression is at most
	\[
	(1-t_0)R+\frac{L}{2}t_0^2D^2=B_0.
	\]
	By the definition of \(C\), \(B_0\le C LD^2/(k_0+1)\), so the induction base \(k=1\) holds.
	For \(k\ge1\), assume that \(\delta_k(x^*)\le C LD^2/(k+k_0)\). By Lemma \ref{general_recurrence} and Lemma \ref{EA_err}, we obtain
	\[
	\begin{aligned}
	\delta_{k+1}(x^*)&\le\left(1-\frac{c_1}{k+k_0+1}\right)\delta_k(x^*)\\
	&\quad+\frac{2c_0c_1LD^2}{(k+k_0)(k+k_0+1)}
	+\frac{c_1^2LD^2}{2(k+k_0+1)^2}.
	\end{aligned}
	\]
	Let \(n:=k+k_0\). Substituting the induction hypothesis gives
	\[
	\delta_{k+1}(x^*)
	\le\left(1-\frac{c_1}{n+1}\right)\frac{C LD^2}{n}
	+\frac{2c_0c_1LD^2}{n(n+1)}
	+\frac{c_1^2LD^2}{2(n+1)^2}.
	\]
	Using
	\[
	\left(1-\frac{c_1}{n+1}\right)\frac{C}{n}
	=\frac{C}{n+1}-\frac{C(c_1-1)}{n(n+1)},
	\]
	we obtain
	\[
	\begin{aligned}
		\delta_{k+1}(x^*)
		&\le\frac{C LD^2}{n+1}
		+\frac{LD^2}{n(n+1)}
		\left[
		2c_0c_1+\frac{c_1^2}{2}\frac{n}{n+1}
		-C(c_1-1)
		\right]\\
		&\le\frac{C LD^2}{n+1},
	\end{aligned}
	\]
	where the last inequality follows from
	\[
	2c_0c_1+\frac{c_1^2}{2}\frac{n}{n+1}-C(c_1-1)
	\le 2c_0c_1+\frac{c_1^2}{2}-C(c_1-1)
	\le0,
	\]
	using \(n/(n+1)<1\) and
	\(C\ge(2c_0c_1+c_1^2/2)/(c_1-1)\). {This completes the induction and proves \eqref{EA_rate_bound}.}
	\end{proof}

\subsection{Long-term averaging}\label{sec:LA}

Finally, we consider the long-term averaging (LA) scheme. The generic error estimate in Lemma \ref{err_lemma} is not sufficient to establish a decaying averaged-gradient error for this scheme. We therefore state explicitly the additional error condition under which an $O(1/k)$ objective-difference bound and gap convergence can be obtained. The constant $C_e$ below is an assumed error constant, not an algorithmic parameter. Its existence has not been established for the LA scheme.

\begin{theorem}\label{LA_cond}
	Assume that (A1) and (A2) hold and let \(\{x^k\}\) be generated by Algorithm \ref{algo2} with the LA parameters \eqref{LA}. Suppose, in addition, that there exists a constant \(C_e>0\) such that
	\[
	E_{k+1}\le\frac{C_eLD}{k+1},\qquad k\ge0.
	\]
	Then, for every \(x^*\in\Omega\) and every \(k\ge1\),
	\begin{equation}\label{LA_cond_rate}
		\delta_k(x^*)\le\frac{(4C_e+2)LD^2}{k+1}.
	\end{equation}
\end{theorem}

\begin{proof}
	By Lemma \ref{general_recurrence} and the assumed bound, we have
	\[
	\delta_{k+1}(x^*)
	\le\left(1-\frac{2}{k+2}\right)\delta_k(x^*)
	+\frac{4C_eLD^2}{(k+1)(k+2)}
	+\frac{2LD^2}{(k+2)^2}.
	\]
	For \(k=0\), since \(t_0=1\) and \(E_1=0\), we obtain
	\[
	\delta_1(x^*)\le\frac{LD^2}{2}
	\le\frac{(4C_e+2)LD^2}{2},
	\]
	since \(4C_e+2>2\). This establishes the base case \(k=1\).
	Now assume that
	\[
	\delta_k(x^*)\le\frac{(4C_e+2)LD^2}{k+1}
	\]
	for some \(k\ge1\). Then
	\[
	\begin{aligned}
		\delta_{k+1}(x^*)
		&\le\left(1-\frac{2}{k+2}\right)\frac{(4C_e+2)LD^2}{k+1}
		+\frac{4C_eLD^2}{(k+1)(k+2)}
		+\frac{2LD^2}{(k+2)^2}\\
		&=LD^2\left[
		\frac{k(4C_e+2)}{(k+1)(k+2)}
		+\frac{4C_e}{(k+1)(k+2)}
		+\frac{2}{(k+2)^2}
		\right]\\
		&=\frac{(4C_e+2)LD^2}{k+2}
		-\frac{2LD^2}{(k+1)(k+2)}
		+\frac{2LD^2}{(k+2)^2}\\
		&\le\frac{(4C_e+2)LD^2}{k+2}.
	\end{aligned}
	\]
	Here the penultimate equality uses
	\[
	\frac{k(4C_e+2)+4C_e}{(k+1)(k+2)}
	=\frac{4C_e+2}{k+2}-\frac{2}{(k+1)(k+2)},
	\]
	and the last inequality follows from
	\[
	\frac{2}{(k+2)^2}\le\frac{2}{(k+1)(k+2)}.
	\]
	This completes the induction and proves \eqref{LA_cond_rate}.
\end{proof}

\begin{theorem}\label{LA_gap_convergence}
	Assume that (A1) holds, that the LA parameters \eqref{LA} are used, and that there exists \(C_e>0\) such that \(E_{k+1}\le C_eLD/(k+1)\) for all \(k\ge0\). Then \(\theta(x^k)\to0\) and \(\vartheta^{k+1}\to0\).
\end{theorem}
\begin{proof}
	By the assumed error bound, \(E_{k+1}\to0\), \(\sum_{k=0}^{\infty}t_kE_{k+1}<\infty\) and \(\sum_{k=0}^{\infty}t_k^2<\infty\). Since \(t_k=2/(k+2)\) satisfies \(t_k\to 0\) and \(kt_k\to2>0\), the conditions (i)--(iii) of Proposition \ref{gap_convergence} hold. Consequently, \(\theta(x^k)\to0\) and \(\vartheta^{k+1}\to0\).
\end{proof}

\begin{remark}\label{rem:LA}
	The constant $C_e$ in Theorems \ref{LA_cond} and \ref{LA_gap_convergence} is not an algorithmic parameter, and no explicit value or existence proof is currently available for the LA scheme. {The estimates established so far do not provide the required bound on $E_{k+1}$.}
	\begin{enumerate}
		\renewcommand{\theenumi}{\roman{enumi}}
		\renewcommand{\labelenumi}{\rm(\theenumi)}
		\item \emph{The generic error bound does not decay.} Lemma \ref{err_lemma} and the update rule only give
		\[
		E_{k+1}\le(1-\alpha_k)LD=\frac{k}{k+2}LD,
		\]
		which is \(O(1)\) and tends to \(LD\). Thus this estimate alone does not imply \(E_{k+1}=O(1/k)\). In particular, it does not establish the existence of a constant \(C_e\) such that \(E_{k+1}\le C_eLD/(k+1)\); using this bound to force that inequality would require \(C_e\ge k(k+1)/(k+2)\), which is unbounded. This does not rule out the possibility that the actual error satisfies the stronger bound; it only means that the generic estimate is insufficient to prove it.
		\item \emph{The resulting recurrence only yields boundedness.} Under (A2), for \(\alpha_k=t_k=2/(k+2)\), substituting the generic error bound into Lemma \ref{general_recurrence} gives
		\[
		\delta_{k+1}(x^*)
		\le\left(1-\frac{2}{k+2}\right)\delta_k(x^*)
		+\frac{4k+2}{(k+2)^2}LD^2.
		\]
		If \(\delta_k(x^*)\le2LD^2\), then the right-hand side is at most
		\[
		\frac{2k^2+8k+2}{(k+2)^2}LD^2\le2LD^2,
		\]
		because \(2k^2+8k+2\le2(k+2)^2\). More generally, taking \(M=\max\{\delta_0(x^*),2LD^2\}\), the same calculation shows that \(\delta_k(x^*)\le M\) for all \(k\). Thus the recurrence gives boundedness but does not imply a decaying upper bound on \(\delta_k(x^*)\).
		\item \emph{Why the {single-objective} argument in \cite{zhang2021accelerating} does not apply.} {In the single-objective Frank--Wolfe analysis with long-term averaging}, the proof uses the {single-objective} surrogate gap, whose key point is that the search point minimizes the {surrogate}. In the multiobjective case, \(s^{k+1}\) minimizes
		\[
		\max_{i\in\langle m\rangle}\{H_i^{k+1}(s)-H_i^{k+1}(x^k)\},
		\]
		not \(\max_{i\in\langle m\rangle} H_i^{k+1}(s)\), because the constants \(H_i^{k+1}(x^k)\) depend on \(i\). Thus the componentwise monotonicity used in the {single-objective proof} is not available (see Remark \ref{rem:constants}), and the {single-objective argument} does not extend directly.
	\end{enumerate}
	{Consequently, the hypothesis of Theorem \ref{LA_cond} is not known to hold for the LA scheme, and an unconditional one-sided \(O(1/k)\) upper bound remains an open problem. The assumed averaged-gradient error bound is sufficient for the rate in Theorem \ref{LA_cond} and for the gap convergence in Theorem \ref{LA_gap_convergence}.}
\end{remark}

\begin{remark}\label{rem:descent_rate}
	The estimates in Theorems \ref{convergence_sa0}, \ref{EA_rate} and \ref{LA_cond} are one-sided in general. If, in addition, the iterates are componentwise nonincreasing and \(x^*\) is a {weakly} Pareto optimal accumulation point of \(\{x^k\}\), then \(F_i(x^k)\ge F_i(x^*)\) for all \(i\) and all \(k\), and hence \(\delta_k(x^*)\ge0\). In this case the one-sided bounds become genuine \(O(1/k)\) rates for \(\delta_k(x^*)\). The step-size rules analyzed in this paper are not assumed to guarantee componentwise descent.
\end{remark}

\section{Numerical experiments}\label{num}

In this section, we present numerical experiments on a simple test problem and two machine learning applications, MultiMNIST and CelebA. All experiments are implemented in Python. We compare the following four algorithms:

\begin{itemize}
	\item \textbf{MCondG}: MCondG with the diminishing step size \cite{assunccao2021conditional};
	\item \textbf{WAG-SA}: MCondG-WAG with short-term averaging;
	\item \textbf{WAG-EA}: MCondG-WAG with exponential averaging;
	\item \textbf{WAG-LA}: MCondG-WAG with long-term averaging.
\end{itemize}

At iteration \(k\), given vectors \(G_i\in\R^n\), \(i=1,\ldots,m\), the subproblem
\[
\min_{s\in\Omega}\max_{i\in\langle m\rangle}
\langle G_i,s-x^k\rangle
\]
can be written as the convex problem
\begin{equation}\label{num_sub}
	\begin{aligned}
		\min_{s,\tau}\quad & \tau\\
		\text{s.t.}\quad
		& \langle G_i,s-x^k\rangle\leq\tau,
		\qquad i\in\langle m\rangle,\\
		& s\in\Omega.
	\end{aligned}
\end{equation}
For MCondG, the subproblem uses the current gradients \(G_i=\nabla F_i(x^k)\). For WAG-SA, WAG-EA and WAG-LA, the subproblem uses the averaged gradients \(G_i=G_i^{k+1}\) generated by the recursion in Section \ref{sec:params}. All four algorithms use the step size \(t_k=2/(k+2)\), so the comparison isolates the effect of the gradient weighting. The averaging parameters are
\[
\alpha_k=\frac{4k}{4k+1}\quad\text{(SA)},~~~~
\alpha_k=0.8 \quad\text{(EA)},~~~~
\alpha_k=\frac{2}{k+2}\quad\text{(LA)}.
\]

\subsection{Simple test problem}\label{sec:toy}

We consider a modification of the two-objective example in \cite{gonccalves2025improved}. The objective functions  are
\[
F_{1}(x)=\dfrac{1}{2}\|x-b_{1}\|_{2}^2,\qquad F_{2}(x)=\dfrac{1}{2}\|x-b_{2}\|_{2}^2,
\]
where $x\in\Omega=\{x\in\mathbb{R}^{2}:\|x\|_{2}\leq 1\}$. We consider $b_{1}=(-0.6,-0.6)^{\top}$ and $b_{2}=(-0.5,-0.5)^{\top}$. For the numerical experiments, we generate 100 random initial points in \(\Omega\) and run each algorithm for 100 iterations. The subproblem \eqref{num_sub} is solved using CVXPY with the CLARABEL solver.

\begin{figure}[H]
	\centering
	\includegraphics[width=\textwidth]{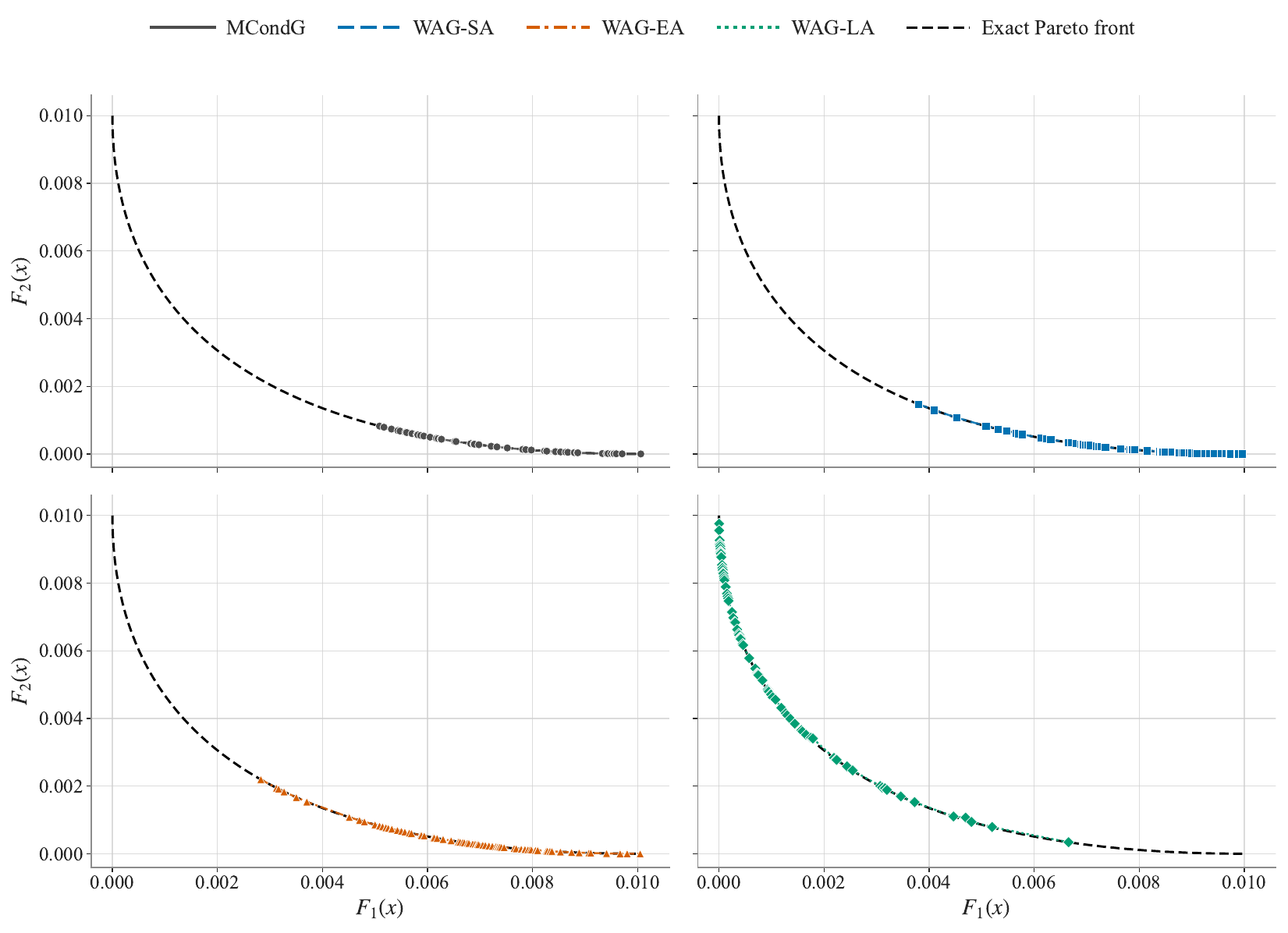}
	\caption{Final solutions obtained by MCondG,WAG-SA,WAG-EA and WAG-LA on the simple test example at 100 iterations.}
	\label{fig:toy}
\end{figure}

\begin{figure}[H]
	\centering
	\includegraphics[width=\textwidth]{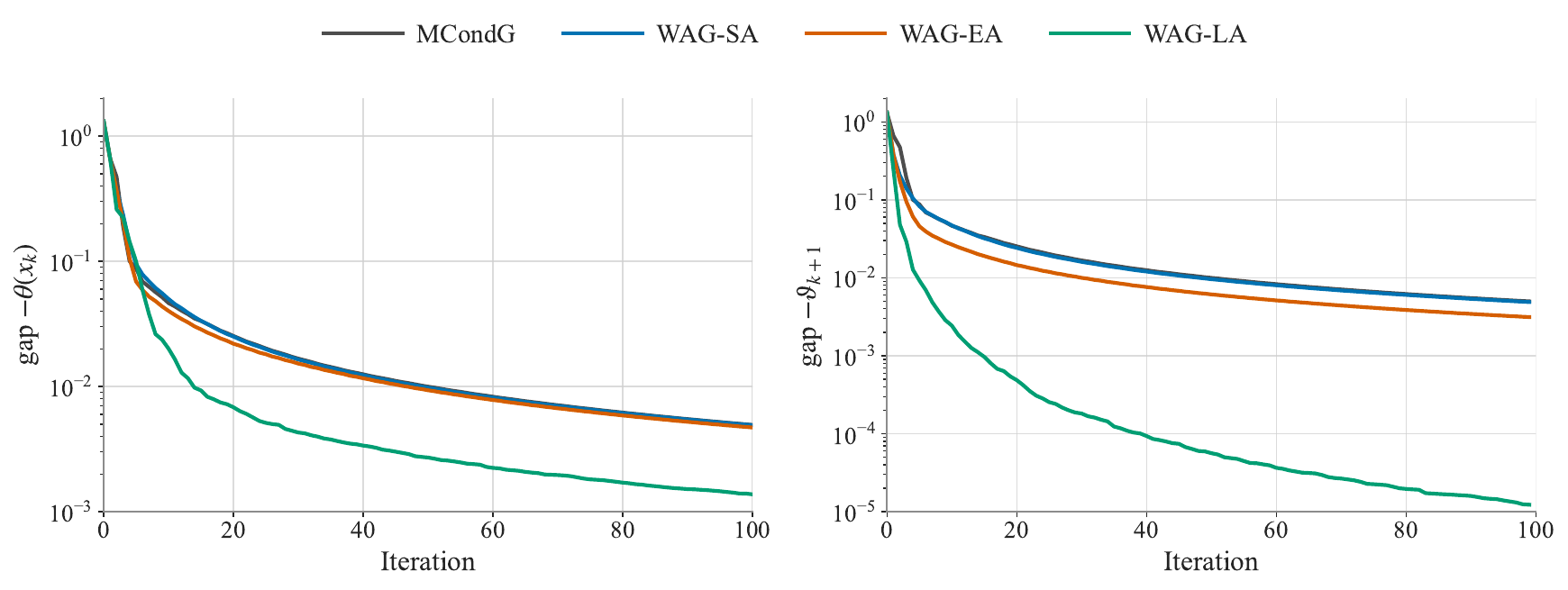}
	\caption{Convergence behaviours of MCondG,WAG-SA,WAG-EA and WAG-LA on the simple test example.}
	\label{fig:toy-theta}
\end{figure}

We plot the final solutions obtained by the four algorithms after 100 iterations in Fig. \ref{fig:toy}. It can be observed that the solutions generated by MCondG are more concentrated toward the lower-right part of the Pareto front. The solutions obtained by WAF-SA and WAG-EA are slightly more spread out than those of MCondG, while the final solutions of WAG-LA exhibit a broader distribution. In addition, we record the average values of the nonnegative gaps \(-\theta(x^k)\) and \(-\vartheta^{k+1}\) over the 100 initial points. As shown in Fig. \ref{fig:toy-theta}, WAG-LA clearly achieves lower values than the other three methods, followed by WAG-EA, whereas MCondG and WAG-SA perform almost identically.

\subsection{Machine learning applications}

We consider two machine learning applications: MultiMNIST multi-task learning and CelebA multi-attribute classification. In these two applications, the feasible set is the Euclidean ball
$\Omega=\{x\in\mathbb{R}^{n}:\|x-x^0\|_2\le r\}$.

\subsubsection{MultiMNIST}\label{sec:multimnist}

MultiMNIST is a two-task digit-classification benchmark introduced in \cite{sabour2017dynamic}, built upon the MNIST handwritten digit dataset \cite{lecun1998gradient}. Each \(28\times28\) image contains two overlapping MNIST digits: Task~L classifies the digit in the upper-left region, while Task~R classifies the digit in the lower-right region.
We adopt the benchmark implementation provided in the LibMTL examples. It constructs \(60{,}000\) training images and \(10{,}000\) test images by superimposing pairs of digits and resizing the resulting composite images to \(28\times28\). The two objectives are the mean cross-entropy losses of the two tasks over the training set.
We use the same CNN architecture as the example code, consisting of a shared encoder with two convolutional layers, a fully connected layer of width 128, and two task-specific two-layer MLP decoders. The network contains \(471{,}444\) parameters. All parameters, including those of the shared encoder and both decoders, constitute the decision vector x. The feasible set is the \(\ell_2\) ball with radius \(r=5\).

\begin{table}[htbp]
	\centering\footnotesize
	\setlength{\tabcolsep}{18pt} 
	\caption{MultiMNIST training results.}
	\label{tab:multimnist}
	\begin{tabular}{ccc}
		\toprule
		Method & Train loss & Train accuracy (\%) \\
		\midrule
		MCondG & 0.9625 & 74.27 \\
		WAG-SA & 0.9544 & 74.63 \\
		WAG-EA & 0.8560 & 77.77 \\
		WAG-LA & \textbf{0.1859} & \textbf{94.71} \\
		\bottomrule
	\end{tabular}
\end{table}

\begin{figure}[H]
	\centering
	\includegraphics[width=\textwidth]{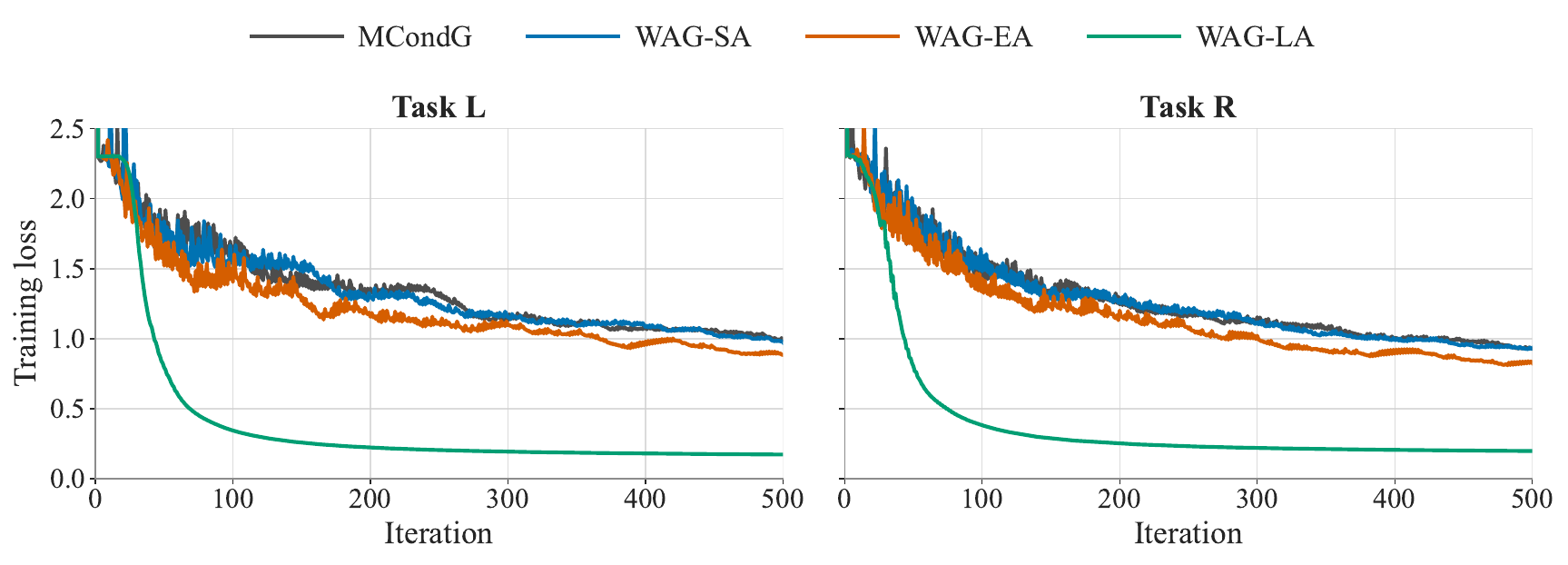}
	\caption{Task-specific training loss obtained by MCondG,WAG-SA,WAG-EA and WAG-LA  on MultiMNIST.}
	\label{fig:mnist-loss}
\end{figure}

\begin{figure}[H]
	\centering
	\includegraphics[width=\textwidth]{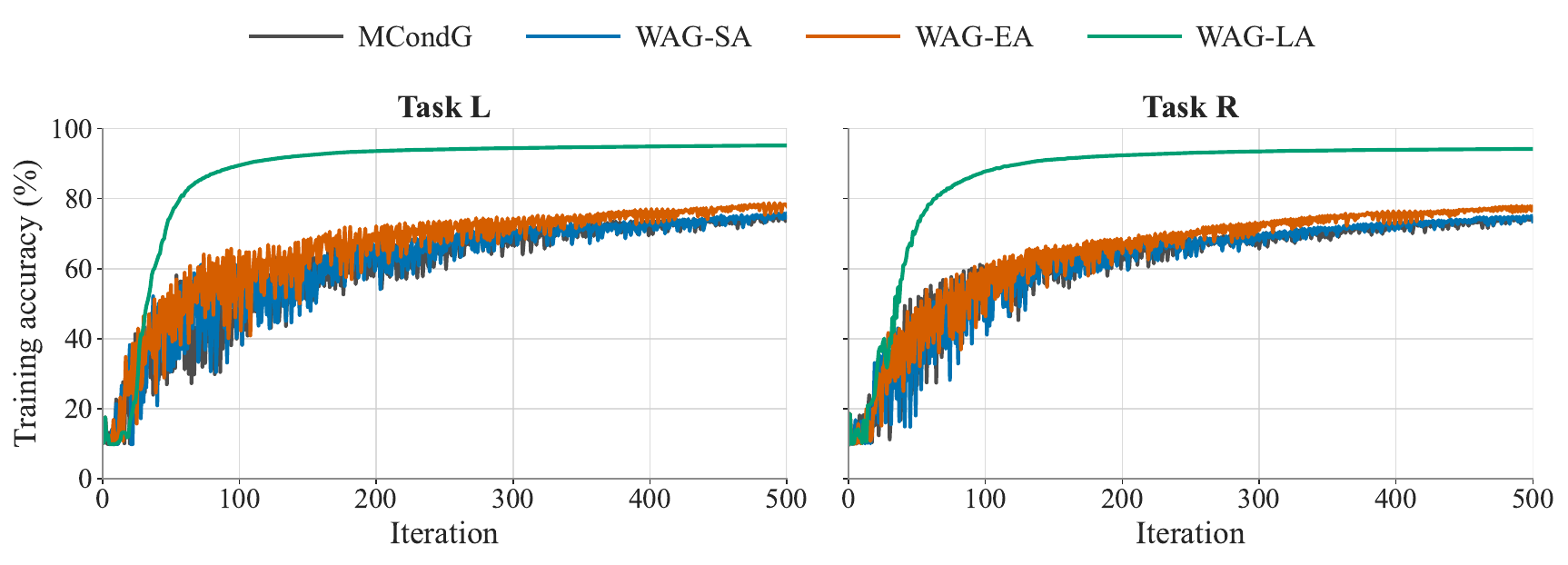}
	\caption{Task-specific training accuracy obtained by MCondG,WAG-SA,WAG-EA and WAG-LA on MultiMNIST.}
	\label{fig:mnist-acc}
\end{figure}

Table \ref{tab:multimnist} and Figs. \ref{fig:mnist-loss}–\ref{fig:mnist-acc} summarize the training results. As shown in the table, WAG-LA achieves both the lowest mean training loss (\(0.1859\)) and the highest mean training accuracy (\(94.71\%\)). WAG-EA ranks second, with a training loss of \(0.8560\) and an accuracy of \(77.77\%\). In contrast, WAG-SA (\(0.9544\), \(74.63\%\)) and MCondG (\(0.9625\), \(74.27\%\)) exhibit comparable performance.

The loss curves in Fig. \ref{fig:mnist-loss} show that MCondG, WAG-SA, and WAG-EA continue to improve substantially after the 100th iteration. In contrast, WAG-LA rapidly diverges from the other methods and remains consistently lower after the initial transient. Figure \ref{fig:mnist-acc} presents the corresponding training accuracy.
After the initial iterations, WAG-LA consistently achieves the highest accuracy, reaching \(88.69\%\) at the 100th iteration and \(94.71\%\) at the 500th iteration. For comparison, MCondG reaches \(52.40\%\) and \(74.27\%\), WAG-EA reaches \(55.76\%\) and \(77.77\%\), and WAG-SA reaches \(53.32\%\) and \(74.63\%\) at these two iterations.

\subsubsection{CelebA}\label{sec:celeba}

CelebA is a large-scale facial attribute dataset with 40 binary annotations per image \cite{liu2015deep}. We formulate a 40-objective learning problem by treating each attribute as an independent binary classification task, where each objective is defined as the average binary cross-entropy loss over the training images. Due to the computational cost of training all 40 tasks on the full dataset, we use a subset of 1,024 images resized to \(32\times32\), obtained from the LibMTL data cache. The model consists of a pretrained ResNet-18 encoder \cite{he2016deep}, which produces 512-dimensional shared features, and 40 task-specific MLP decoders with architecture \(512\to128\to2\). The entire network contains \(13{,}813{,}392\) parameters, which constitute the decision variable x. We adopt the \(\ell_2\) ball  with radius \(r=2.5\). At each iteration, full-batch gradients are computed over all 1,024 images.

\begin{figure}[H]
	\centering
	\includegraphics[width=0.5\textwidth]{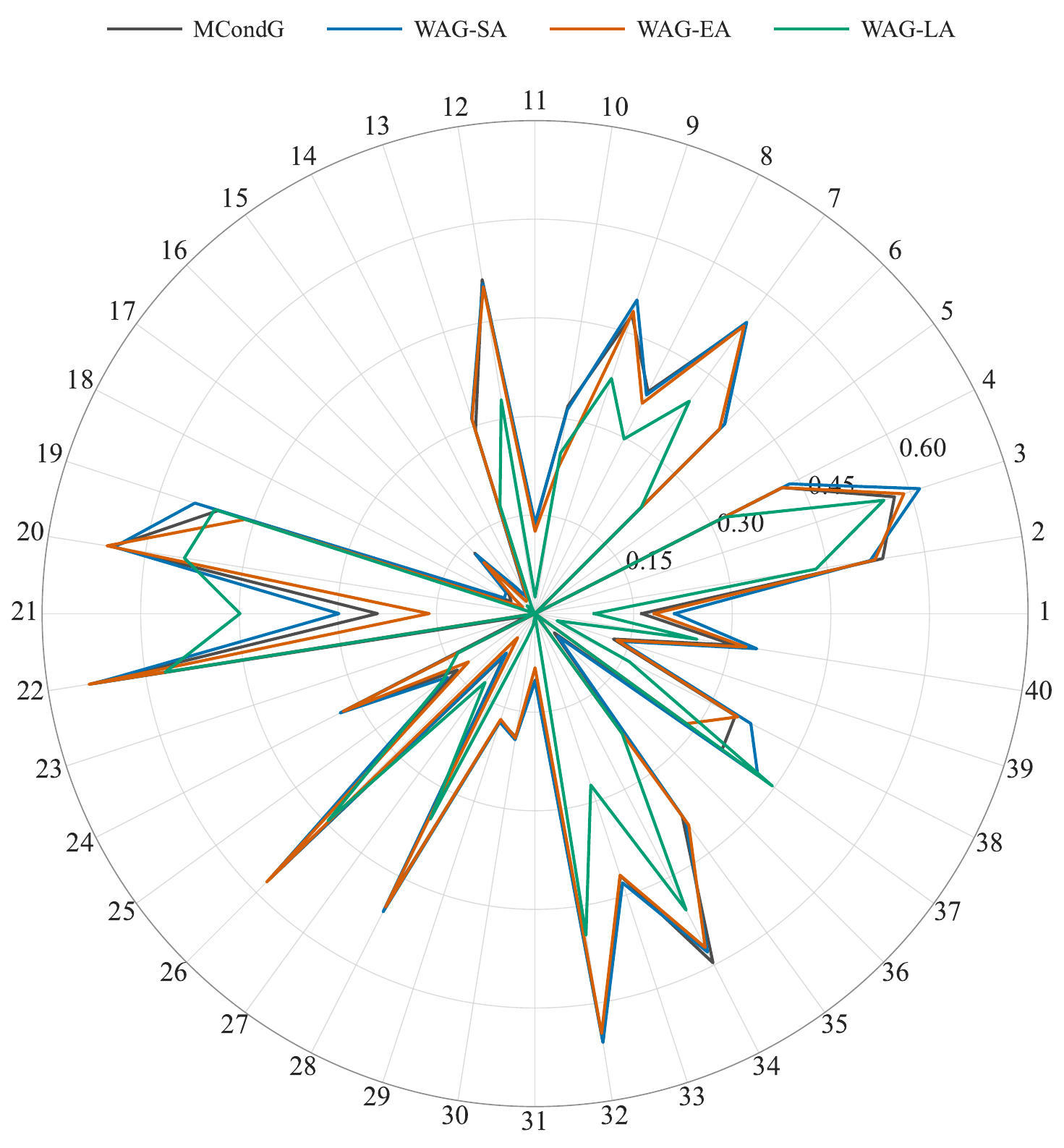}
	\caption{Per-attribute training losses obtained by MCondG,WAG-SA,WAG-EA and WAG-LA on the CelebA.}
	\label{fig:celeba-loss}
\end{figure}

After 100 iterations, the mean training losses
(mean $\pm$ standard deviation) are $0.3570\pm0.0035$ for MCondG,
$0.3586\pm0.0009$ for WAG-SA, $0.3186\pm0.0040$ for WAG-EA,
and $0.2283\pm0.0081$ for WAG-LA. Thus, WAG-LA achieves the lowest
training loss, followed by WAG-EA, whereas WAG-SA performs
comparably to MCondG. After 500 iterations, the
corresponding losses are $0.3111$, $0.3215$, $0.2998$ and
$0.2321$, respectively. The radar chart in Fig. \ref{fig:celeba-loss} shows the per-attribute
behaviour at iteration 500. Note that smaller radial values indicate lower training losses. As shown in the figure, WAG-LA has a lower training loss than MCondG
on $34$ of the $40$ attributes, followed by WAG-EA. 

\section{Conclusion}\label{sec:conclusion}

In this paper, we proposed a multiobjective conditional gradient method that uses weighted averages of historical gradients. We established a weighted-linearization representation of the averaged-gradient subproblem, clarified the role of objective-dependent additive constants, and derived an explicit bound on the averaged-gradient error. For the short-term scheme and for admissible exponential averaging parameters, we proved a one-sided upper bound on the minimum componentwise objective difference and showed that the standard gap function and the averaged-gradient subproblem gap converge to zero. Consequently, all accumulation points are Pareto critical. For the long-term scheme, we obtained conditional rate and gap-convergence results under an additional averaged-gradient error assumption and explained why the single-objective surrogate-gap argument does not extend directly. The numerical experiments illustrate the behavior of the proposed schemes. Future research will focus on extending the weighted averaging strategy for historical gradients to multi-objective conditional gradient methods incorporating adaptive step sizes \cite{assunccao2021conditional} and away-step variants \cite{gonccalves2024away}.

\end{document}